\documentclass[a4paper,english,numberwithinsect]{lipics-v2021}

\usepackage{microtype,enumitem}
\usepackage[capitalise,noabbrev,nameinlink]{cleveref}
\hypersetup{
  hidelinks,
  pdftitle={The parameterized diameter problem for permutation groups},
  pdfauthor={Markus Lohrey},
  pdfsubject={A[2]-completeness of co-pDIAMETER},
  pdfkeywords={permutation groups, diameter, parameterized complexity, A[2]}
}

\nolinenumbers

\theoremstyle{plain}
\newtheorem{problem}[theorem]{Problem}
\crefname{problem}{Problem}{Problems}
\Crefname{problem}{Problem}{Problems}
\creflabelformat{enumi}{#2#1#3}

\newcommand{\N}{\mathbb N}
\newcommand{\Z}{\mathbb Z}
\newcommand{\F}{\mathbb F}
\newcommand{\Sym}{\operatorname{\mathsf{Sym}}}
\newcommand{\id}{\mathrm{id}}
\newcommand{\A}{\mathsf{A}}
\newcommand{\W}{\mathsf{W}}
\newcommand{\FPT}{\mathsf{FPT}}
\newcommand{\fpt}{\mathsf{fpt}}
\newcommand{\lfpt}{\leq^{\fpt}}
\newcommand{\pMC}{\mathsf{pMC}}
\newcommand{\pDIAMETER}{\mathsf{pDIAMETER}}
\newcommand{\coPD}{\mathsf{co}\text{-}\mathsf{pDIAMETER}}
\newcommand{\Eval}{\operatorname{\mathsf{eval}}}
\DeclareMathOperator{\diam}{\mathsf{diam}}
\DeclareMathOperator{\poly}{\mathsf{poly}}

\title{The parameterized diameter problem for permutation groups}
\titlerunning{The parameterized diameter problem for permutation groups}
\author{Markus Lohrey}{Universit\"at Siegen, Germany}{}{https://orcid.org/0000-0002-4680-7198}{}
\authorrunning{M. Lohrey}

\hideLIPIcs

\begin{document}

\maketitle

\begin{abstract}
The diameter problem for permutation groups asks whether every element
of a given permutation group that is specified by a set of generators is a product
of at most $k$ generators. 
We consider the parameterized variant of this problem, where $k$ is the parameter. 
We show that the complementary problem, which asks whether some group element has length greater than
$k$, is $\A[2]$-complete under fpt-reductions. Hardness already holds for
elementary abelian groups of exponent two.
\end{abstract}

\section{Introduction}

How many moves suffice to solve a mechanical puzzle like Rubik's Cube from every reachable
position? If the moves permute a set of pieces, this question leads to the
diameter of a permutation group. For the $3\times3\times3$ Rubik's Cube,
a quarter turn or a half turn of one face counts as one move in the
half-turn metric. Rokicki, Kociemba, Davidson, and Dethridge showed that
the diameter in this metric is exactly~$20$ \cite{Roki13}. For the
$n\times n\times n$ cube, where $n$ is a positive integer and one may turn
any single slice, Demaine et al.\ proved that the diameter grows as
$\Theta(n^2/\log n)$ \cite{DemaineEtAl2011}.

Let $G$ be a finite group with a generating set $S\subseteq G$.
The length $|g|_S$ of an element $g\in G$ is the least number of factors
from $S$ whose product is $g$. The diameter $\diam(G,S)$ is the maximum
of these lengths. Equivalently, it is the diameter of the directed Cayley
graph with edges from $g$ to $gs$ for $g\in G$ and $s\in S$. 
The diameter of finite groups has been intensively studied in group theory,
where the generating set $S$ is often assumed to be closed under inverses,  
although this has only a small influence on the diameter \cite{Babai2006}.
A famous conjecture of Babai and Seress states that for every nonabelian finite simple
group $G$ and every generating set $S$, $\diam(G,S)$ is polynomial in $\log |G|$ \cite{BabaiS88}. 
For symmetric and alternating groups, Helfgott and
Seress proved that the diameter is quasipolynomially bounded in the permutation degree for every
generating set \cite{HeSe14}. For arbitrary finite groups,
Eberhard et al.\ obtained diameter bounds in terms of composition factors and
abelian sections \cite{EberhardMainiSabatiniTracey2026}.

In the computational diameter problem for permutation groups, the input consists of a set $S \subseteq \Sym(d)$ of permutations on $d$ elements and a number $k$. The question is whether $\diam(G,S) \leq k$, where $G$ is the permutation group generated by $S$. 
A related problem is the length problem for permutation groups, where the input contains, besides $S$ and $k$, a target permutation $g \in G$ and the question is whether
$|g|_S \leq k$. In these problems, the encoding of $k$ matters. Already a single permutation $g \in \Sym(d)$ can generate a cyclic group whose diameter with respect to $\{g\}$
is superpolynomial in $d$. Even and Goldreich showed that for a unary-encoded $k$, the diameter problem is
$\mathsf{NP}$-hard, whereas the length problem is $\mathsf{NP}$-complete \cite{EvenG81}. The exact complexity of the diameter problem for a unary-encoded $k$ turned
out to be $\Pi_2^{\mathsf P}$-complete already for
elementary abelian $2$-groups. This follows from a result of McLoughlin on
the covering radius of binary linear codes \cite{McLoughlin1984} and was
proved independently in the permutation group setting by Lohrey and Rosowski
\cite{LohreyRosowski2023}. For the arguably more natural binary encoding of $k$, Jerrum proved
$\mathsf{PSPACE}$-completeness for the length problem even for 2-generated permutation groups \cite{Jerrum1985}. 
Finally, Lohrey and Thumm recently proved that the diameter problem for a binary-encoded $k$ is also 
$\mathsf{PSPACE}$-complete \cite{LohreyThumm2026}. 

A naive algorithm for solving the diameter problem enumerates all products of at most $k$ generators from $S \subseteq \Sym(d)$
and compares the number of distinct products with the group order $|G|$ that can be computed
in polynomial time \cite{FurstHopcroftLuks}. The running time of this algorithm is $\poly(d) \cdot |S|^{k+1}$. If $|S|$ is big, 
this is infeasible already for small $k$. In contrast, a running time of $\poly(d,|S|) \cdot c^k$ for a constant $c$ would
be feasible also for larger values of $k$. This is the underlying idea of fixed-parameter tractability that aims to 
confine the dependence on $k$ (which is called the parameter) to a multiplicative factor in the
running time. In general, parameterized complexity investigates parameterized problems in which the input contains a parameter $k$.
The central class $\FPT$ (fixed-parameter tractable) in parameterized complexity theory consists of all parameterized problems that
can be solved in time $\poly(n) \cdot f(k)$, where $n$ is the total input length, $k$ is the parameter and $f$ is an arbitrary computable function; see \cite{FlumG06}.

The parameterized variant of the diameter problem, denoted by $\pDIAMETER$, takes the diameter bound $k$ as the parameter.
The encoding of the parameter $k$ is not relevant in the parameterized setting. The main result of this paper yields an indication against
$\pDIAMETER \in \FPT$. To explain this, we need the parameterized complexity classes $\A[i]$. 
These classes can be defined using the model-checking problem of first-order logic for finite relational structures \cite{FlumGrohe2005,FlumG06}: Is a given first-order sentence
$\Phi$ true in a given finite relational structure $\mathcal{A}$? Here, we take the length of the input sentence $\Phi$ as a parameter.
Moreover, we restrict $\Phi$ to a $\Sigma_i$-sentence, i.e., a first-order sentence in prenex normal form, whose quantifier prefix starts with
 $\exists$ and alternates between $\exists$ and $\forall$ at most $i-1$ times. 
 The resulting parameterized model-checking problem is denoted by $\pMC(\Sigma_i)$. Finally, $\A[i]$ is the class of all parameterized problems
 that are fpt-reducible (the parameterized variant of polynomial-time reducibility) to $\pMC(\Sigma_i)$. It is conjectured that already $\A[i]$ is strictly larger than $\FPT$.
 The main result of this paper is:
 
\begin{theorem}
\label{thm:main}
The problem $\coPD$ (the complement of $\pDIAMETER$) is $\A[2]$-complete under fpt-reductions. Hardness
already holds for the case where the input permutations generate an
elementary abelian group $(\Z/2\Z)^r$ viewed as a subgroup of $\Sym(2r)$.
\end{theorem}
Note that $\coPD$ asks whether $|g|_S>k$ for some $g\in G$. 
For $\A[2]$-hardness of $\coPD$ (\cref{sec:hardness}), we reduce the problem
\textsf{Clique Dominating Set} to $\coPD$. In \textsf{Clique Dominating Set}, the input
consists of a finite graph and integers
$p,q$, where $p+q$ is the parameter. The question is whether there is a set of $p$ vertices whose closed neighborhood
intersects every clique of size $q$. This problem is $\A[2]$-complete \cite[Theorem~8.20]{FlumG06}.
Our reduction from \textsf{Clique Dominating Set} to $\coPD$ uses ideas from the $\Pi_2^{\mathsf P}$-hardness
proof of the (unparameterized) diameter problem for a unary-encoded bound $k$ \cite[Theorem~3.1]{LohreyRosowski2023}.

For membership in $\A[2]$ (\cref{sec:membership}), we present an fpt-reduction from
$\coPD$ to $\pMC(\Sigma_2)$. For the proof we first compute from the input permutation group $G$ 
a short subgroup chain $G = H_0 > H_1 > \cdots > H_r=1$ where $r \leq k+1$ and every index $[H_{i-1}:H_i]$ is bounded polynomially
in the input length of the $\coPD$-instance. Such a chain exists if $|G| \le |S|^k$. If this does not hold and the identity permutation 
belongs to $S$ (which can always be assumed), then the $\coPD$-instance must be positive.
With the help of this subgroup chain, we can express the multiplication of $k$
permutations from the input generating set $S$ by a circuit whose size is solely bounded in terms
of the parameter $k$. Every inner gate of this circuit computes a certain normal form for the product of two input permutations
and these gate functions can all be computed in polynomial time too. The evaluation of such a circuit is then translated into the evaluation
of a quantifier-free first-order formula, which then easily yields the desired $\Sigma_2$-sentence.

\subparagraph*{Related work.}

The diameter problem for finite elementary abelian 2-groups, i.e., groups of the form $(\Z/2\Z)^d$, is the same as the problem \textsf{Covering Radius Upper Bound}
 from \cite[p.~800]{McLoughlin1984}, where the problem was shown to be $\Pi_2^{\mathsf P}$-complete when the covering radius bound $k$ is given in unary notation. Hence, as a byproduct
 of \cref{thm:main} we obtain $\A[2]$-completeness of the parameterized variant of the complement of \textsf{Covering Radius Upper Bound}.
 
The parameterized variant of the length problem (does $|g|_S \leq k$ hold for a given element $g$ of the input permutation group $G = \langle S \rangle$?)
with the length bound $k$ as the parameter has been studied in \cite{CaiChenDowneyFellows1997,Lohrey2026,LohreyRosowski2025}.
In \cite[Theorem~6]{CaiChenDowneyFellows1997} it was shown that this problem is $\W[1]$-hard.\footnote{The classes $\W[i]$ of the $\W$-hierarchy are
defined similarly to the classes $\A[i]$. To obtain $\W[i]$, one further restricts the defining model-checking problem $\pMC(\Sigma_i)$ for $\A[i]$ by bounding the length of every
$\exists$- or $\forall$-block in the quantifier prefix by one, except for the first $\exists$-block.} This lower bound was recently improved in 
\cite{Lohrey2026} to $\W[2]$-hardness. The best known upper bound for the parameterized length problem for permutation groups 
is $\W^{\mathsf{func}}[2]$.\footnote{The class $\W^{\mathsf{func}}[2]$ is defined in the same way as $\W[2]$, except that in the defining model-checking problem
one allows structures that may also contain functions (and not only relations) \cite[Definition~8.56]{FlumG06}. It is easy to see that for the purpose of model-checking one can replace functions by
relations, but this introduces additional quantifiers.}

\section{Preliminaries}
\label{sec:preliminaries}

\subsection{General notation}
\label{sec:general}

The symbol $\biguplus$ is used for disjoint unions.
For integers $a,b \in \Z$, write
$[a,b]=\{z\in\Z:a\leq z\leq b\}$; this set is empty when $a>b$.
We use $\N=\{0,1,2,\ldots\}$. For a tuple $\bar a = (a_1, a_2, \ldots, a_k)$ and $i \in [1,k]$ we write $\bar{a}[i] = a_i$.
For two tuples $\bar a = (a_1, a_2, \ldots, a_k)$ and $\bar a' = (a'_1,a'_2, \ldots, a'_l)$, we write $\bar a\bar a' = (a_1, a_2, \ldots, a_k,a'_1,a'_2, \ldots, a'_l)$
for the combined tuple.
Throughout, $\log$ denotes the logarithm to base~$2$.
We write $\poly(n)$ for an arbitrary polynomial in $n$. 

Let $\Gamma$ be a finite alphabet.
For a word $w \in \Gamma^\ast$, we write $|w|$ for its length and $w[i]$ for its $i$-th letter, where $1 \leq i \leq |w|$. The empty word is denoted by $\varepsilon$.

\subsection{Parameterized complexity and relational model checking}
\label{sec:model-checking}

For a detailed introduction to parameterized complexity theory, the reader should consult the monograph \cite{FlumG06}.
A \emph{parameterized problem} is a subset
$L\subseteq\Gamma^*\times\N$ for a finite alphabet $\Gamma$. For a pair
$(u,k)\in\Gamma^*\times\N$, we call $k$ the parameter. For a fixed number
$d\in\N$, the $d$-th slice of $L$ is
$L_d=\{(u,d)\in L:u\in\Gamma^*\}$. The class $\FPT$ of
\emph{fixed-parameter tractable problems} consists of all parameterized
problems that can be decided in time $f(k) \cdot \poly(|u|)$ for a computable
function $f:\N\to\N$.

An \emph{fpt-reduction} from $L_1\subseteq\Gamma_1^*\times\N$ to
$L_2\subseteq\Gamma_2^*\times\N$ is a computable function $R : \Gamma_1^*\times\N \to \Gamma_2^*\times\N$ 
 such that there exist computable functions $f:\N\to\N$ and $h:\N\to\N$ with the following properties for all
 $(u,k) \in \Gamma_1^*\times\N$:
\begin{itemize}
\item $(u,k)\in L_1$ if and only if $R(u,k)\in L_2$;
\item $R(u,k)$ can be computed in time $f(k)\cdot\poly(|u|)$.
\item $R(u,k)=(u',k')$ implies $k'\leq h(k)$.
\end{itemize}
We write $L_1\lfpt L_2$ if there is an fpt-reduction from $L_1$ to $L_2$, and
$L_1\equiv^{\fpt}L_2$ if $L_1 \lfpt L_2 \lfpt L_1$. For a
parameterized problem $L$, its fpt-closure $[L]^{\fpt}$ is the class of all
parameterized problems $K$ with $K\lfpt L$.

We fix a countably infinite set of variables. A \emph{relational
signature} $\sigma$ is a finite set of relation symbols, where every
$r\in\sigma$ has an arity $\alpha(r)\geq1$. A finite
\emph{relational $\sigma$-structure} is a tuple
$\mathcal A=(U,(r^{\mathcal A})_{r\in\sigma})$, where $U$ is a finite
nonempty set and $r^{\mathcal A}\subseteq U^{\alpha(r)}$. The set $U$ is
called the universe of $\mathcal A$. We represent relations by explicitly
listing their tuples. No function or constant symbols are allowed.

\emph{Relational first-order formulas} are built from atomic formulas
$r(x_1,\ldots,x_{\alpha(r)})$ and $x=y$ using the Boolean operators
$\neg$, $\wedge$, and $\vee$, and the quantifiers $\exists x$ and
$\forall x$. Here, $r \in \sigma$, and $x,y,x_1, \ldots, x_{\alpha(r)}$ are variables.
We use implication $\to$ and
other Boolean connectives as abbreviations. A \emph{sentence} is a
formula without free variables, i.e., every occurrence of a variable is bound by a quantifier. 
For a sentence $F$, we write $\mathcal A\models F$ if $F$ is true in $\mathcal A$.

The length $|F|$ is defined inductively by
\begin{itemize}
\item $|x=y|=3$,
\item $|r(x_1,\ldots,x_a)|=1+a$,
\item $|F\wedge G|=|F\vee G|=1+|F|+|G|$,
\item $|\neg F|=|\exists x F|=|\forall x F|=1+|F|$.
\end{itemize}
For a class $\mathsf C$ of first-order sentences, the parameterized
model-checking problem is defined as follows.
\begin{problem}[parameterized model checking for $\mathsf C$, $\pMC(\mathsf C)$ for short]\rm~\\
Input: a sentence $F\in\mathsf C$ and a finite structure $\mathcal A$ over
its signature.\\
Parameter: the length $|F|$ of the formula $F$.\\
Question: Does $\mathcal A\models F$ hold?
\end{problem}
Let $\Sigma_2$ be the class of first-order sentences of the form
\begin{equation} \label{eq:sigma-2}
\exists x_1\cdots\exists x_k\;
 \forall y_1\cdots\forall y_l : F,
\end{equation}
where $F$ is quantifier-free. Both $k$ and $l$ are unrestricted. 
In \cite{FlumGrohe2005} the parameterized complexity class $\A[2]$ is defined as 
\begin{equation}
 \A[2]=\bigl[\pMC(\Sigma_2)\bigr]^{\fpt}.
 \label{eq:A2}
\end{equation}
We make use of a special parameterized $\A[2]$-complete graph problem.
Let $G=(V,E)$ be a finite simple undirected graph with edge set
$E\subseteq\binom{V}{2}$, where $\binom{V}{2}$ is the set of two-element
subsets of $V$. For a vertex $u\in V$, let
$N[u]=\{u\}\cup\{v\in V:\{u,v\}\in E\}$ be its closed neighborhood,
and for $X\subseteq V$ put $N[X]=\bigcup_{u\in X}N[u]$. A
\emph{$q$-clique} is a set $Y\subseteq V$ with $|Y|=q$ and
$\binom{Y}{2}\subseteq E$. We say that $X \subseteq V$ \emph{dominates the clique}
$Y$ if $Y\cap N[X]\neq\emptyset$. The parameterized problem \textsf{Clique Dominating Set} is defined as follows:
\begin{problem}[\textsf{Clique Dominating Set}]\rm~\\
Input: a finite simple undirected graph $G = (V,E)$ and $p,q\in\N$.\\
Parameter: $p+q$.\\
Question: Is there a set $X \subseteq V$ with $|X|=p$ such that $X$ dominates every
$q$-clique in $G$?
\end{problem}
This problem is $\A[2]$-complete under fpt-reductions
\cite[Theorem~8.20]{FlumG06}.

\subsection{Groups and permutations} \label{sec:group}

We assume that the reader is familiar with basic concepts from group theory.
In this paper, we only deal with finite groups.

Assume that $G$ is a group and $H \leq G$ is a subgroup. When we speak of cosets of $H$ in $G$, 
we always mean right cosets $Hg$. The index $[G:H]$ of $H$ in $G$ is the number of right cosets 
(since we restrict to finite groups, the index is also finite). A \emph{right transversal} for $H$ in $G$
is a subset of $G$ that contains exactly one representative from each coset $Hg$.

Let $G$ be a finite group and $S \subseteq G$. By $\langle S\rangle$ we denote the smallest
subgroup of $G$ that contains $S$. If $G=\langle S\rangle$, then $S$ is called a generating 
set of $G$. 
Assume now that $G=\langle S\rangle$. For $i \geq 0$ let
\[
 S^i =\{s_1\cdots s_i :s_1,\ldots,s_i \in S\},\qquad
 S^{\leq k}=\bigcup_{i=0}^k S^i,
\]
where $S^0=\{\id\}$. Since $G$ is finite, every inverse of an element of $S$ is
a nonnegative power of that element. Hence, there is a $k \geq 0$ with $G = S^{\le k}$. 
For $g\in G$, define
\[
 |g|_S=\min\{i\in\N:g\in S^i\},\qquad
 \diam(G,S)=\max\{|g|_S:g\in G\}.
\]
Thus $\diam(G,S)\leq k$ if and only if $G=S^{\leq k}$. 

For a finite nonempty set $\Omega$, we denote by $\Sym(\Omega)$ the group of
all permutations on $\Omega$. Permutations act on the right. Thus, for a point $a\in \Omega$ and permutations $g,h\in\Sym(\Omega)$, we write $ag$ for
the image of $a$ under $g$, and $a(gh)=(ag)h$.
The identity permutation is denoted by $\id$. 
Every permutation $g \in \Sym(\Omega)$ is a product of disjoint \emph{cycles}. 
The cycle that maps $a_{i-1}$ to $a_{i \bmod m}$ for $i \in [1,m]$ is written
as $(a_0, a_1, \ldots, a_{m-1})$; the length of this cycle is $m$.  A transposition is a 
cycle of length two. 

We write $\Sym(d)$ if $\Omega=[1,d]$ for $d \ge 1$; it is also called the \emph{symmetric group of degree} $d$. An input permutation
$g\in\Sym(d)$ is represented by the list $(1g,\ldots,dg)$, which is also called the \emph{one-line 
representation} of $g$.
A permutation group is a subgroup of $\Sym(d)$. We represent a permutation group by a list of 
generators. The degree $d$ will be part of
the input in our setting. 

In \cref{sec:membership} we use some algorithms for permutation groups that are given by a generating set.
For a given permutation group $G \leq \Sym(d)$ one can compute in polynomial time the pointwise 
stabilizer chain
\begin{equation}
 G=G_0\geq G_1\geq\cdots\geq G_d=\{\id\},
 \label{eq:point-chain-prel}
\end{equation}
where $G_i=\{g\in G:\omega g=\omega\text{ for every }\omega\in[1,i]\}$ for $i\in[1,d]$
is the stabilizer of the point $i$ in $G_{i-1}$.
The orbit-stabilizer identity gives
\begin{equation}
 d_i := [G_{i-1}:G_i]\leq d.
 \label{eq:elementary-indices-prel}
\end{equation}
A generating set for every $G_i$ and a right
 transversal $T_i$ for $G_i$ in $G_{i-1}$ ($i \in [1,d]$)
can be computed in polynomial time by the stabilizer chain machinery; see
\cite{FurstHopcroftLuks} and \cite[Chapters~4 and~5]{Seress}.
Since $|G| = \prod_{i=1}^d d_i$, one can compute the group order $|G|$ in polynomial time.

Our lower bound proof will use the standard permutation representation of the elementary abelian group $(\Z/2\Z)^r$.
This group can be represented as the subgroup of $\Sym(2r)$ that is generated by all transpositions $(2i-1, 2i)$ for 
$i \in [1,r]$.

In this paper, we are interested in the following parameterized problem:

\begin{problem}[parameterized diameter, $\pDIAMETER$ for short]\rm~\\
Input: permutations $g_1,\ldots,g_m\in\Sym(d)$ in one-line notation and
an integer $k\in\N$.\\
Parameter: $k$.\\
Question: Is $\langle g_1,\ldots,g_m\rangle=
\{g_1,\ldots,g_m\}^{\leq k}$?
\end{problem}

The complementary problem $\coPD$ asks whether there exists
\[
 h\in\langle g_1,\ldots,g_m\rangle
       \setminus\{g_1,\ldots,g_m\}^{\leq k}.
\]
In contrast to the classical (nonparameterized) version of the diameter problem, the encoding of the diameter bound $k$ (unary or binary)
is not relevant for $\pDIAMETER$. For definiteness, we choose the binary encoding of $k$.

\section{Hardness for A[2]}
\label{sec:hardness}

In this section we prove the $\A[2]$-hardness part of \cref{thm:main}.
\begin{theorem}
\label{thm:hardness}
The problem $\coPD$ is $\A[2]$-hard when restricted to the case where the input permutations generate an
elementary abelian group $(\Z/2\Z)^r$ viewed as a subgroup of $\Sym(2r)$.
\end{theorem}
We reduce \textsf{Clique Dominating Set} from \cref{sec:model-checking}
to $\coPD$. For each choice of $p$ vertices, we will construct a group
element that can be written as a short word over the generators
if and only if the chosen vertices fail to dominate some $q$-clique. We
will also show that if every choice fails, then every group element has
a short word.

\subsection{The clique conditions and the two encodings}

Let $G=(V,E)$ and $p,q\in\N$ be an instance of \textsf{Clique Dominating Set},
and set $n=|V|$.  If $p>n$ or $q=0$, the instance is negative. Indeed, in
the first case there is no set of $p$ vertices, and in the second case
no set dominates the empty clique. If $p\leq n$ and $q>n$, the instance
is positive since there is no $q$-clique.
Hence, we can assume that $0 \le p \leq n$ and $1\leq q\leq n$.

Let $\F_2$ be the field with two elements,\footnote{At the end, we only need the additive group $\Z/2\Z$ of $\F_2$, but in the 
 proof of \cref{thm:hardness} it will be convenient to use vector spaces over $\F_2$.}
and put $\ell=\max\{1,\lceil\log n\rceil\}$ and $D=\F_2^\ell$. We have
$n\leq |D|\leq 2n$. Compute in polynomial time a surjection $\pi:D\to V$ and define the two relations
$R_0=\{(a,b)\in D^2:\pi(b)\notin N[\pi(a)]\}$ and
$R_1=\{(a,b)\in D^2:\{\pi(a),\pi(b)\}\in E\}$. Let
$\mathcal Z=\{x_1,\ldots,x_p,y_1,\ldots,y_q\}$ be a set of $p+q$
distinct variables taking values in $D$. We define the set of constraints 
\begin{equation}
\mathcal C = \{ R_0(x_i,y_j) : i\in[1,p],\ j\in[1,q] \} \cup \{ R_1(y_i,y_j) : 1\leq i<j\leq q \} .
 \label{eq:clique-conditions}
\end{equation}
Note that the two variables in a constraint are different.
Let $s=|\mathcal C|=pq+\binom{q}{2}$.

For $\bar a=(a_1,\ldots,a_p)\in D^p$, put
$X_{\bar a}=\{\pi(a_i):i\in[1,p]\}$. We say that an assignment
$\rho:\mathcal Z\to D$ \emph{extends} $\bar a$ if $\rho(x_i)=a_i$ for all
$i\in[1,p]$. Then there is an extension of $\bar a$ that satisfies all constraints in \labelcref{eq:clique-conditions} 
if and only if some $q$-clique is disjoint from $N[X_{\bar a}]$.
Indeed, the constraints $R_1(y_i,y_j)$ ensure that the vertex set $Y=\{ \pi(\rho(y_i)) : i\in[1,q]\}$ is a $q$-clique
and the constraints $R_0(x_i,y_j)$ ensure that $Y \cap N[X_{\bar a}] = \emptyset$. Conversely, 
if some $q$-clique $Y$ is disjoint from $N[X_{\bar a}]$, then we can choose 
 preimages of the vertices in $Y$ under $\pi : D \to V$ to obtain an extension
 of $\bar a$ that satisfies all constraints from \labelcref{eq:clique-conditions}.

For every set $X$ of $p$ vertices there is a $\bar a\in D^p$ with $X=X_{\bar a}$.
Note that if $|X_{\bar a}|<p$ for some $\bar a \in D^p$ 
and $X_{\bar a}$ dominates every $q$-clique, then we can enlarge $X_{\bar a}$ to a set
of size $p$ that dominates every $q$-clique. We have thus shown:

\begin{lemma} \label[lemma]{lemma:equiv-clique-dom}
The following statements are equivalent:
\begin{itemize}
\item There is $X \subseteq V$ with $|X|=p$ such that $X$ dominates every
$q$-clique in $G$.
\item There is $\bar a\in D^p$ that has no extension satisfying all constraints from \labelcref{eq:clique-conditions}.
\end{itemize}
\end{lemma}
Put $U=\F_2\times D\times D \cong \F_2^{2 \ell+1}$. For $a\in D$, the two \emph{encodings} of
$a$ are the elements of
\begin{equation}
 P_a=\{(0,a,0),(1,0,a)\}\subseteq U.
 \label{eq:two-encodings}
\end{equation}
The sets $P_a$ are pairwise disjoint. Thus an element of $U$ encodes at
most one value in $D$.

\begin{lemma}
\label[lemma]{lem:two-encodings}
For every $a\in D$ and $w\in U$ there exists $u\in P_a$ such that either
$w+u \in P_a$ or $w+u \notin \bigcup_{b \in D} P_b$.
\end{lemma}
\begin{proof}
The case that there is $u \in P_a$ with $w+u \notin \bigcup_{b \in D} P_b$ is clear.
Otherwise $w+(0,a,0) \in P_{b}$ and $w+(1,0,a) \in P_{c}$ for $b,c \in D$.
The first coordinates of $w+(0,a,0)$ and $w+(1,0,a)$ differ. Hence, by
exchanging $b$ and $c$ if needed, we get
$\{ w+(0,a,0), w+(1,0,a) \} = \{ (0,b,0), (1,0,c) \}$.
We obtain $(1,b,c) = (0,b,0)+(1,0,c) = w+(0,a,0)+w+(1,0,a) = (1,a,a)$, i.e., $b=c=a$.
\end{proof}

\subsection{The group and its generators}

Put $\mathcal B=\mathcal Z\uplus\mathcal C$. The diameter bound of the
output instance is $k=|\mathcal B|=p+q+s$, which is bounded in terms of the input parameter $p+q$. We use the additive group
\begin{equation}
 H=D^p\oplus\F_2^{\mathcal B}\oplus U^{\mathcal{C} \times [1,2]} \cong \F_2^{p \ell + p + q + (4 \ell+3)s}.
 \label{eq:hard-group}
\end{equation}
The first summand $D^p$ records the values of $x_1,\ldots,x_p$. 
For every $\beta \in \mathcal B$ we write $e_\beta\in\F_2^{\mathcal B}$ for the corresponding 
unit vector with $e_\beta(\beta')=1$ if and only if $\beta=\beta'$.
In the third summand $U^{\mathcal{C} \times [1,2]}$, for each constraint $R_j(z_1,z_2)\in\mathcal C$ and each $i \in [1,2]$,
there is a coordinate with values in $U$ for the variable $z_i$. 

We define a set $S\subseteq H$ of generators as follows:
\begin{enumerate}[label=\textup{(\roman*)},ref=(\roman*)]
\item\label{item:generator-variable} 
For all variables $z\in\mathcal Z$, $a \in D$, and $\delta\in\F_2$, include all $(\overline{a}, \delta e_z, f) \in H$, where
$\overline{a} \in D^p$ and $f : \mathcal{C} \times [1,2] \to U$ satisfy the following:
\begin{align}\label{eq:cond(i)1}
\forall i \in [1,p] : \ \overline{a}[i]  \ = & \ \begin{cases}
a & \text{ if } z = x_i, \\
0 & \text{ else, }
\end{cases} \\ \label{eq:cond(i)2}
\forall (\gamma,i) \in \mathcal{C} \times [1,2] : \ f(\gamma,i) \ \in & \ 
 \begin{cases}
P_a & \text{ if } \gamma = R(z_1, z_2) \text{ and } z = z_i, \\
\{0\} & \text{ else.}
\end{cases}
\end{align}
\item\label{item:generator-constraint} For all constraints $\gamma=R(z_1,z_2)\in\mathcal C$, $\delta\in\F_2$
and $v_1, v_2 \in U$ that satisfy the condition $\forall b_1, b_2 \in D: v_1 \in P_{b_1} \wedge v_2 \in P_{b_2} \to (b_1, b_2) \in R$, 
include $(0, \delta e_\gamma, f) \in H$, where
\[
f(\gamma', i) = \begin{cases}
v_i & \text{ if } \gamma' = \gamma, \\
0 & \text{ else. }
\end{cases}
\]
\item\label{item:generator-basis} Include all $(e, 0, 0)$ and $(0,0,e')$ where $e$ is a standard basis vector of $D^p \cong \F_2^{p \ell}$ 
and $e'$ is a standard basis vector of $U^{\mathcal{C} \times [1,2]} \cong \F_2^{2s(2 \ell+1)}$.
\end{enumerate}
We have $\langle S\rangle=H$. The basis vectors from \labelcref{item:generator-basis} generate the first
and third summands. For every $\beta\in\mathcal B$ there is a generator with
$\F_2^{\mathcal B}$-component $e_\beta$. If $\beta$ is a variable, this holds by \labelcref{item:generator-variable}. If $\beta = R(z_1, z_2)$ is a constraint, this 
holds by \labelcref{item:generator-constraint} even if the relation $R$
is empty, since $(0,0,b)\in U \setminus \bigcup_{a \in D} P_a$ for $b\in D\setminus\{0\}$,
and such a $b$ exists by $\ell\geq1$. Adding suitable basis vectors to
the generator shows $(0,e_\beta,0) \in \langle S\rangle$.

\subsection{Correctness and size of the reduction}

Let $\mathbf 1\in\F_2^{\mathcal B}$ be the all-one vector. Since we use additive notation for $H$,
$S^{\leq k}$ denotes the set of sums of at most $k$ elements of $S$ with repetitions allowed.

\begin{lemma}
\label[lemma]{lem:clique-targets}
Let $\bar a=(a_1,\ldots,a_p)\in D^p$. The following three statements are equivalent.
\begin{enumerate}
\item\label{item:target-one} $(\bar a,\mathbf 1,0)\in S^{\leq k}$.
\item\label{item:extension} $\bar a$ has an extension satisfying all constraints in \labelcref{eq:clique-conditions}.
\item\label{item:all-targets} $(\bar a,\eta,f)\in S^{\leq k}$ for every
      $\eta\in\F_2^{\mathcal B}$ and $f\in U^{\mathcal C\times[1,2]}$.
\end{enumerate}
\end{lemma}
\begin{proof}
Assume \labelcref{item:target-one}. We will derive \labelcref{item:extension}. Since every generator has at most one nonzero bit in the $\F_2^{\mathcal B}$-component from \labelcref{eq:hard-group}, a sum
of at most $k=|\mathcal B|$ generators with $\F_2^{\mathcal B}$-component $\mathbf 1$
contains exactly one generator with $\F_2^{\mathcal B}$-component $e_\beta$ for each
$\beta\in\mathcal B$. Write it as $(\overline{a}_\beta, e_\beta, f_\beta)$, so that
\[
\sum_{\beta \in \mathcal B} (\overline{a}_\beta, e_\beta, f_\beta) = (\bar a,\mathbf 1,0).
\]
None of the basis vectors from \labelcref{item:generator-basis} occurs in the sum. 
For each $z\in\mathcal Z$, let
$\rho(z)\in D$ be the value $a \in D$ used in \labelcref{item:generator-variable} to form the generator $(\overline{a}_z, e_z, f_z)$.
For every $i \in [1,p]$,
only the generator $(\overline{a}_{x_i}, e_{x_i}, f_{x_i})$ 
can contribute to coordinate $i$ of $D^p$. Hence $\rho(x_i)=a_i$,
and $\rho$ extends $\bar a$.

Consider a constraint $\gamma=R(z_1,z_2)\in\mathcal C$. For each $i\in[1,2]$, only the generators $(\overline{a}_{z_i}, e_{z_i}, f_{z_i})$
and $(\overline{a}_\gamma, e_\gamma, f_\gamma)$
 can contribute to coordinate $(\gamma,i)$ of $U^{\mathcal{C} \times [1,2]}$. Since $(\bar a,\mathbf 1,0)$
has a zero in the $U^{\mathcal{C} \times [1,2]}$-component, we have
$f_\gamma(\gamma,i)=f_{z_i}(\gamma,i)$. The condition on the generator $(\overline{a}_{z_i}, e_{z_i}, f_{z_i})$ from \labelcref{item:generator-variable}
implies $f_\gamma(\gamma,i)=f_{z_i}(\gamma,i) \in P_{\rho(z_i)}$ for $i \in [1,2]$.
By the condition on the generator $(\overline{a}_\gamma, e_\gamma, f_\gamma)$ from \labelcref{item:generator-constraint}, we get
$(\rho(z_1),\rho(z_2))\in R$. Thus $\rho$ satisfies every constraint
in $\mathcal C$, which proves \labelcref{item:extension}.

Assume \labelcref{item:extension}. We will derive \labelcref{item:all-targets}. Fix an extension $\rho:\mathcal Z\to D$ of $\bar a$
satisfying all constraints in \labelcref{eq:clique-conditions}. Consider
$(\bar a,\eta,f)$ with $\eta\in\F_2^{\mathcal B}$ and $f\in U^{\mathcal C\times[1,2]}$.
We show that $(\bar a,\eta,f) \in S^{\le k}$.

For every $\beta\in\mathcal B$, we define an element $(\overline{a}_\beta, \eta(\beta) e_\beta, f_\beta) \in H$,
where $\overline{a}_\beta$ and 
$f_\beta:\mathcal C\times[1,2]\to U$ are defined as follows.
\begin{enumerate}[label=(\textup{\alph*}),ref=(\alph*)]
\item For $\beta\in\mathcal C \cup \{y_1,\ldots,y_q\}$ set $\overline{a}_\beta = 0$, and for
$i \in [1,p]$ set $\overline{a}_{x_i}[i] = a_i$ and $\overline{a}_{x_i}[j] = 0$ for $j \in [1,p] \setminus \{i\}$.
\item\label{item:constraint-coordinates} For each constraint $\gamma=R(z_1,z_2)\in\mathcal C$ and $i\in[1,2]$,
apply \cref{lem:two-encodings} with $a=\rho(z_i)$ and $w=f(\gamma,i)$.
We obtain $u\in P_{\rho(z_i)}$ such that $f(\gamma,i)+u$ belongs to
$P_{\rho(z_i)}$ or $U \setminus \bigcup_{b\in D}P_b$. Put
$f_{z_i}(\gamma,i)=u\in P_{\rho(z_i)}$ and $f_\gamma(\gamma,i)=f(\gamma,i)+u$.
All other values of the functions $f_\beta$ are zero. Note that $f_\gamma(\gamma,i)=f(\gamma,i)+f_{z_i}(\gamma,i) \in P_{\rho(z_i)} \cup (U \setminus \bigcup_{b\in D}P_b)$.
\end{enumerate}
We claim that every $(\overline{a}_\beta, \eta(\beta) e_\beta, f_\beta)$ belongs to $S$. For this we have to fix the choices in \labelcref{item:generator-variable} and \labelcref{item:generator-constraint}.
For $z\in\mathcal Z$, take $a=\rho(z)$ in \labelcref{item:generator-variable}. Then $\overline{a}_{x_i}[i] = a_i = \rho(x_i)$ for every $i \in [1,p]$ and
$f_z(\gamma,j)\in P_a$ for every $\gamma=R(z_1, z_2)$ with $z_j=z$. Moreover, all other coordinates of $\overline{a}_z$
and values of $f_z$ are zero. Hence, \labelcref{eq:cond(i)1,eq:cond(i)2} imply $(\overline{a}_z, \eta(z) e_z, f_z) \in S$.

For each $\gamma=R(z_1,z_2)\in\mathcal C$, take $v_i=f_\gamma(\gamma,i) =f(\gamma,i)+f_{z_i}(\gamma,i)$
for $i\in[1,2]$ in \labelcref{item:generator-constraint}. By \labelcref{item:constraint-coordinates}, $v_i$ belongs to $P_{\rho(z_i)}$ or $U \setminus \bigcup_{b\in D}P_b$. 
Assume now that $b_1,b_2\in D$ are such that $v_1\in P_{b_1}$ and $v_2\in P_{b_2}$.
Then $b_i=\rho(z_i)$ for $i\in[1,2]$, since the sets
$P_b$ are pairwise disjoint. Hence $(b_1,b_2)\in R$ because $\rho$
satisfies the constraint $\gamma=R(z_1,z_2)$. This verifies the condition from \labelcref{item:generator-constraint} and shows that 
$(\overline{a}_\gamma, \eta(\gamma) e_\gamma, f_\gamma)\in S$.

It remains to show that
\begin{equation} \label{eq:2->3}
\sum_{\beta \in \mathcal B} (\overline{a}_\beta, \eta(\beta) e_\beta, f_\beta) =  (\bar a,\eta,f).
\end{equation}
For the first and second components, this is clear. Moreover, for every $\gamma = R(z_1,z_2) \in \mathcal C$ and $i \in [1,2]$, the choice in \labelcref{item:constraint-coordinates} gives
$f_\gamma(\gamma,i)= f(\gamma,i)+f_{z_i}(\gamma,i)$, i.e., 
$f(\gamma,i)=f_\gamma(\gamma,i)+f_{z_i}(\gamma,i)$. Since only $(\overline{a}_\gamma, \eta(\gamma) e_\gamma, f_\gamma)$ and
$(\overline{a}_{z_i}, \eta(z_i) e_{z_i}, f_{z_i})$ contribute to the $(\gamma,i)$-coordinate of $U^{\mathcal C \times [1,2]}$, this shows
\labelcref{eq:2->3}. Since $k = |\mathcal{B}|$, we obtain \labelcref{item:all-targets}.

Finally, \labelcref{item:target-one} is clearly a special case of \labelcref{item:all-targets}.
\end{proof}

\begin{proof}[Proof of \cref{thm:hardness}]
By \cref{lem:clique-targets}, $H=S^{\leq k}$ if and only if every
$\bar a\in D^p$ has an extension satisfying all constraints in
\labelcref{eq:clique-conditions}, which by \cref{lemma:equiv-clique-dom} is
equivalent to $(G,p,q)$ being a negative instance of \textsf{Clique Dominating Set}.
This shows the correctness of our reduction.

The group $H$ is isomorphic to $\F_2^{p \ell + p + q + (4 \ell+3)s}$ and can be realized
by a permutation group of degree $2r$ with $r= p \ell + p + q + (4 \ell+3)s$ as described 
at the end of \cref{sec:group} (here we only use the additive group $\Z/2\Z$ of $\F_2$).
Recall that $\ell=\max\{1,\lceil\log n\rceil\}$ and $s = pq+\binom{q}{2}$.

Each variable $z\in\mathcal Z$ occurs in at most $p+q$ constraints.
By \labelcref{item:generator-variable} it gives rise to at most $2|D|\,2^{p+q} \leq n \cdot 2^{p+q+2}$ generators. For each constraint
$\gamma=R(z_1,z_2)\in\mathcal C$ there are at most
$2|U|^2 = 2^{4 \ell+3} \leq 128 n^4$ generators. To list them, enumerate the pairs
$(v_1,v_2)\in U^2$. If there are $b_1, b_2 \in D$ with
$v_1 \in P_{b_1}$ and $v_2 \in P_{b_2}$, then test whether $(b_1,b_2)\in R$
using the graph $G$.
Finally, there are at most $p \ell+ 2s(2\ell+1)$ basis vectors in \labelcref{item:generator-basis}.

This shows that the set $S$ can be computed in time $2^{p+q} \cdot \poly(n)$. Recall that $p+q$ is the parameter
of the \textsf{Clique Dominating Set} instance. Moreover, the parameter of the computed $\coPD$ instance is $k = p+q+s$,
which is bounded in terms of $p+q$. This shows that the reduction is fpt.
\end{proof}

\section{Membership in A[2]}
\label{sec:membership}

In this section we prove the upper bound from \cref{thm:main}:

\begin{theorem}
\label{thm:membership}
There is an fpt-reduction from $\coPD$ to $\pMC(\Sigma_2)$.
In particular, $\coPD\in\A[2]$.
\end{theorem}

Let $g_1,\ldots,g_m\in\Sym(d)$ and $k\in\N$ be the input for $\coPD$ and define $S = \{ g_1,\ldots,g_m \}$ and 
$G=\langle S \rangle$. One can easily exclude the border cases
$G=\{\id\}$ and $k=0$. Hence assume that $k\geq1$ and $G\neq\{\id\}$.
W.l.o.g.~we can also assume that $\id \in S$, which implies $S^k = S^{\le k}$.
Hence, it remains to translate the statement $G \neq S^k$ into a model-checking statement 
$\mathcal{A} \models \Phi$ for a $\Sigma_2$-sentence $\Phi$ whose size is bounded solely 
by the parameter $k$. 
Recall that we assume $k$ to be encoded in binary.

\subsection{The order test}
\label{sec:order-test}

We can compute the size $|G|$ in polynomial time; see \cref{sec:group}.
There are at most $m^k$ words of length $k$ over the set $S$.
Therefore, $|G|>m^k$ implies $G\neq S^k$.

One can check in polynomial time the condition $|G|>m^k$ even for a
binary-encoded $k$. Let $2^j$ be the largest power of two that appears in the binary expansion of $k$.
One then computes by repeated squaring all
powers $m^{2^i}$ for $i \in [0,j]$ and stops when $m^{2^i} \ge |G|$ holds for some 
$i \in [0,j]$, in which case $m^k \ge |G|$.
Otherwise one can compute the binary encoding of $m^k$ by multiplying at most $\lfloor\log_2 k\rfloor+1$ numbers $m^{2^i} < |G|$ of polynomial bit length.

If it turns out that $|G|>m^k$, then $G\neq S^k$ and we can produce a positive instance of $\pMC(\Sigma_2)$.
For the rest of the proof we assume that $|G| \leq m^k$ and define
\begin{equation}
 n=\max\{2,d,m\}.
 \label{eq:base-bound}
\end{equation}
We then have
\begin{equation}
 |G|\leq m^k\leq n^k.
 \label{eq:small-order}
\end{equation}

\subsection{A short subgroup chain}
\label{sec:short-chain} 

For the next step we compute in polynomial time the stabilizer chain 
\begin{equation}
 G=G_0\geq G_1\geq\cdots\geq G_d=\{\id\},
 \label{eq:point-chain}
\end{equation}
where $G_i=\{g\in G:\omega g=\omega\text{ for every }\omega\in[1,i]\}$ is represented by a generating set; see 
\cref{sec:group}. Recall that
\begin{equation}
 d_i := [G_{i-1}:G_i]\leq d\leq n.
 \label{eq:elementary-indices}
\end{equation}
In addition, we compute in polynomial time a right transversal $U_i$ for $G_i$ in $G_{i-1}$ ($i \in [1,d]$).
W.l.o.g.~we can assume that $\id \in U_i$.

\begin{lemma}
\label[lemma]{lem:short-chain}
One can compute in polynomial time a chain
\begin{equation}
 G=H_0>H_1>\cdots>H_r=\{\id\}
 \label{eq:grouped-chain}
\end{equation}
and right transversals $T_i$ for $H_i$ in $H_{i-1}$ such that
\begin{equation}
 1\leq r\leq k+1,\qquad
 \id\in T_i,\qquad |T_i|=[H_{i-1}:H_i]\leq n^2.
 \label{eq:short-chain-bounds}
\end{equation}
Moreover, $[H_{i-1}:H_i]\geq n$ for every $i<r$.
\end{lemma}
\begin{proof}
Every group $H_i$ in \labelcref{eq:grouped-chain} is some $G_a$.
We set $H_0 = G_0 = G$.
For $0 \le a \le b \le d$ let $d_{a,b} = \prod_{p = a+1}^b d_p$ (which is $1$ if $a=b$). This is the index of $G_b$ in $G_a$.
Assume that $H_{i-1} = G_a$ has been determined. We stop if $G_a = \{\id\}$. Otherwise
we find the smallest $b > a$ such that $d_{a,b} \geq n$ or $G_b = \{\id\}$
and set $H_i = G_b$. Since $d_{a,b-1} < n$ and $d_b \leq d \leq n$, we have $[H_{i-1} : H_i] = d_{a,b} \leq n^2$.
Moreover, if $H_i \neq \{\id\}$, then $[H_{i-1} : H_i] \ge n$. 
This yields the chain \labelcref{eq:grouped-chain}. We obtain 
\[
 n^{r-1}\leq\prod_{i=1}^r[H_{i-1}:H_i]=|G|\leq n^k,
\]
which proves $r\leq k+1$.  

The right transversal $T_i$ for $H_i = G_b$ in $H_{i-1} = G_a$ can be obtained as 
\[ T_i = U_b U_{b-1} \cdots U_{a+1}. \]
Its size is bounded by $[G_a:G_b]\leq n^2$ and it contains $\id$.
\end{proof}
Every element $g\in G$ has a unique expression
\begin{equation}
 g=t_rt_{r-1}\cdots t_1,\qquad t_i\in T_i.
 \label{eq:normal-form}
\end{equation}
Define $\tau(g)=(t_1,\ldots,t_r)$.
Note that the order of coordinates in this tuple is the reverse of their order
in the product \labelcref{eq:normal-form}.

For a given $g\in G$, the tuple $\tau(g)$ can be found in polynomial
time by the following standard procedure. Initialize a residual $h$ by $h:= g$. At level $i\in[1,r]$ we
have $h\in H_{i-1}$. Find the unique $t_i\in T_i$ such that
$ht_i^{-1}\in H_i$ and set $h := ht_i^{-1}$. There are at most
$n^2$ candidates for $t_i$, and each membership test can be done in polynomial time. After
level $r$, we have $h\in H_r=\{\id\}$. By construction we have $g t_1^{-1} t_2^{-1} \cdots t_r^{-1} = \id$, i.e., 
$g = t_rt_{r-1}\cdots t_1$.

\subsection{Circuits for products}
\label{sec:local-tables}

Note that $T_i \cap T_j = \{ \id \}$ for all $i<j$.
For every $i \in [1,r+1]$ let
\[
 T_{\geq i}=T_i\cup T_{i+1}\cup\cdots\cup T_r,
\]
where $T_{\ge r+1} = \emptyset$.
For every $a\in T_i$ and $b\in T_{\geq i}$ ($i \in [1,r]$), the product $ab$ belongs
to $H_{i-1}$. Its first $i-1$ entries in $\tau(ab)$ are $\id$. We can therefore define a 
function $\lambda_i : T_i \times T_{\geq i} \to T_i \times T_{i+1} \times \cdots \times T_r$ by
\begin{equation}
 \lambda_i(a,b)=(c_i,\ldots,c_r) \quad\text{such that}\quad
 ab=c_rc_{r-1}\cdots c_i,
 \label{eq:local-table}
\end{equation}
where $a\in T_i$, $b\in T_{\geq i}$, and $c_j\in T_j$. We compute in polynomial time all such tuples $\lambda_i(a,b)$ with $a\in T_i$, $b\in T_{\geq i}$.
There are at most
\begin{equation}
 \sum_{i=1}^r |T_i|\sum_{j=i}^r|T_j|
 \leq n^4\sum_{i=1}^r(r-i+1)=\frac{r(r+1)}2n^4
 \label{eq:table-rows}
\end{equation}
tuples $\lambda_i(a,b)$ and each of them has at most $r \leq k+1$ entries. In addition, we compute in polynomial time the $m$ tuples
$\tau(g_1), \ldots, \tau(g_m)$
for the input elements $g_1, \ldots, g_m$ of the $\coPD$ instance.

In the following, we frequently consider words $w = h_1 h_2 \cdots h_l$ of permutations $h_i \in \Sym(d)$.
When writing such a word in an equality, we always identify the word $w$ with the single permutation obtained by taking the product $h_1 h_2 \cdots h_l$ in $\Sym(d)$.

For every $k, r$ we will define a circuit (or directed acyclic graph) $\mathcal{C}_{k,r}$ with the following properties:
\begin{itemize}
\item The circuit has $kr$ input gates $x_1,\ldots, x_{kr}$ and $r$ output gates $y_1, \ldots, y_r$.
 An input gate has no incoming wires and exactly one outgoing wire, whereas output gates have one incoming wire and no outgoing wires.
\item There is a single constant gate without incoming wires that is labelled with the identity permutation $\id$. It has an arbitrary number of outgoing wires.
\item Every inner gate is labelled with an operation $\lambda_i$ for some $i \in [1,r]$ and has $2$ linearly ordered input wires and $r-i+1$ linearly ordered output wires.\footnote{The linear orders on input and output wires are needed because the input and output of a function $\lambda_i$
are ordered tuples.}
\item For all group elements $h_1, \ldots, h_k \in G$, if the input gates $x_1, \ldots, x_{kr}$ receive the $kr$ group elements in the tuples 
$\tau(h_1), \tau(h_2), \ldots, \tau(h_k)$
($x_j$ with $j=(q-1)r + p$ for $q \in [1,k]$ and $p \in [1,r]$ receives the $p$-th entry of the tuple $\tau(h_q)$), 
then the $r$ output gates $y_1, \ldots, y_r$ evaluate to the $r$ values from the tuple $\tau(h_1 h_2 \cdots h_k)$.\footnote{Evaluation of the circuit
$\mathcal{C}_{k,r}$ is done in the obvious way by evaluating the functions $\lambda_i$ labelling the inner gates of the circuit. A priori it could be the 
case that this leads to an undefined value for a gate. If, for instance, an inner node is labelled with $\lambda_i$ and the pair of permutations coming from the 
input wires is not in the domain $T_i \times T_{\geq i}$ of $\lambda_i$, then the value of the gate would be undefined. Our construction of $\mathcal{C}_{k,r}$ ensures
that this cannot happen.}
\end{itemize}

\begin{lemma}
\label[lemma]{lem:table-evaluation}
For every $k,r$ there exists a circuit $\mathcal{C}_{k,r}$ with the above specification. Its number of gates is bounded by $\mathcal{O}(k r!)$.
\end{lemma}

\begin{proof}
Consider input permutations $h_1, \ldots, h_k$. We first show how to compute the tuple
$\tau(h_1 h_2 \cdots h_k)$. We then argue that the computation can be realized by a fixed circuit 
$\mathcal{C}_{k,r}$ with the above specification. Let $h = h_1 h_2 \cdots h_k$
and $\tau(h_i) = (h_{i,1}, \ldots, h_{i,r})$.

We produce inductively words $w_i \in T_{\ge i}^*$ ($i \in [1,r+1]$) and $t_i \in T_i$ ($i \in [1,r]$) such that
\begin{equation} 
\label{eq:ind-coord}
h = w_i t_{i-1} \cdots t_1
\end{equation}
for every $i \in [1,r+1]$. Since $T_{\ge r+1} = \emptyset$, $w_{r+1}$ must be the empty word.
We start with 
\[ w_1 = \prod_{j=1}^k h_{j,r} h_{j,r-1} \cdots h_{j,1} \in T_{\ge 1}^*, \]
which has length $kr$. This gives \labelcref{eq:ind-coord} for $i = 1$. 

For the induction step, assume that \labelcref{eq:ind-coord} holds for $i \in [1,r]$.
Suppose that $w_i=b_1\cdots b_{\ell}$ with $b_j \in T_{\geq i}$. We process the permutations $b_1,\ldots, b_{\ell}$ in this order and thereby 
store a permutation $a_j \in T_i$ ($j \in [0,\ell]$).
Start with $a_{0}=\id\in T_i$. For
$j\in[1,\ell]$ let
\begin{equation}
 \lambda_i(a_{j-1},b_j)
   =(a_{j},c_{j,i+1},\ldots,c_{j,r}),
 \label{eq:lookup-step}
\end{equation}
where $a_{j-1}, a_j \in T_i$, $c_{j,p} \in T_p$ for $p \in [i+1,r]$ (for $i=r$ there is no $c_{j,p}$) and 
\begin{equation}
 a_{j-1}b_j=c_{j,r}c_{j,r-1}\cdots c_{j,i+1}a_{j}.
 \label{eq:lookup-identity}
\end{equation}
After processing $b_{\ell}$ we obtain the word
\begin{equation}
 w_{i+1}=
 (c_{1,r}\cdots c_{1,i+1})
 (c_{2,r}\cdots c_{2,i+1})\cdots
 (c_{\ell,r}\cdots c_{\ell,i+1}) \in T_{\ge i+1}^*.
 \label{eq:emitted-word}
\end{equation}
Note that $w_{i+1}=\varepsilon$ for $i=r$.
Set $t_i=a_{\ell} \in T_i$. A straightforward induction on $j \in [0,\ell]$ in
\labelcref{eq:lookup-identity} shows that
\begin{equation}
 w_i =  a_0 b_1\cdots b_{\ell} =
 (c_{1,r}\cdots c_{1,i+1})\cdots
 (c_{\ell,r}\cdots c_{\ell,i+1})a_{\ell} = w_{i+1} t_i,
 \label{eq:stage-invariant}
\end{equation}
which yields \labelcref{eq:ind-coord} for $i+1$. Since $w_{r+1}=\varepsilon$, we get $h = t_r t_{r-1} \cdots t_1$,
and uniqueness in \labelcref{eq:normal-form} yields
\begin{equation}
 \tau(h)=(t_1,\ldots,t_r).
 \label{eq:evaluated-coordinates}
\end{equation}
The length of the word $w_{i+1}$ in \labelcref{eq:emitted-word} is $(r-i) \cdot \ell = (r-i) |w_i|$ for $i < r$ (this includes 
the letters for the identity permutation). Since $|w_1| =  r k$, we obtain
\[
 |w_i| = \frac{kr!}{(r-i)!}\quad(i\in[1,r]).
\]
It is straightforward to translate the above algorithm for computing $\tau(h)$ into a circuit. The positions in the word $w_1$ yield the input gates,
and every call of a function $\lambda_i$ corresponds to an inner gate. The constant gate for $\id$ is needed to supply the value
$a_0 = \id$. The output gates correspond to the $t_i$.
The number of inner gates is
\begin{equation}
 \sum_{i=1}^r |w_i|
   =kr!\sum_{i=0}^{r-1}\frac1{i!}<3kr!.
 \label{eq:lookup-count}
\end{equation}
Hence, the total number of gates is bounded by $3kr! + kr + r + 1 \le \mathcal{O}(k r!)$.
This proves the lemma.
\end{proof}

The factorial bound is harmless for an fpt-reduction because
$r\leq k+1$. Importantly, there is no exponent depending on $k$ in the
size of the precomputed tables for the functions $\lambda_i$. The circuit will be
unrolled in the formula, whose length may be an arbitrary computable
function of $k$.

\subsection{The relational structure}
\label{sec:relational-tables}

Let $I=[1,m]$ be the set of indices of the generators $g_1,\ldots,g_m$ from our input instance of $\coPD$,
where the list includes $\id$ as assumed at the beginning of
\cref{sec:membership}. We take as the universe of the relational
structure $\mathcal A$ the set
\begin{equation}
 I\uplus T_{\geq 1} = I \uplus \bigcup_{i=1}^r T_i.
 \label{eq:membership-universe}
\end{equation}
Thus the generator indices are disjoint from the transversal elements.
The identity permutation is a single element of $T_{\geq 1}$ and belongs
to every $T_i$.

For every $i\in[1,r]$ we introduce the unary relation $P_i=T_i$. We also introduce the unary relation $E=\{\id\}$ for the constant gate of $\mathcal C_{k,r}$.
For $i\in[1,r]$ the binary relation $C_i$ gives the $i$-th coordinate
of each generator. Using the tuple notation from \cref{sec:general},
we set
\begin{equation}
 C_i=\{(a,\tau(g_a)[i]):a\in I\}.
 \label{eq:C-relations}
\end{equation}
Finally, for $i\in[1,r]$ and $j\in[i,r]$, we define the ternary relation 
\[ R_{i,j} = \{ (a,b,c) : a\in T_i, b\in T_{\geq i}, c= \lambda_i(a,b)[j-i+1] \}.
\]
Hence for $a\in T_i$, $b\in T_{\geq i}$ and $c_j\in T_j$ ($j\in[i,r]$)
we have
\begin{equation}
 \lambda_i(a,b)=(c_i,\ldots,c_r)
 \quad\Longleftrightarrow\quad
 \mathcal A\models\bigwedge_{j=i}^r R_{i,j}(a,b,c_j).
 \label{eq:relational-lookup}
\end{equation}
Since $T_i\cap T_j=\{\id\}$ for $i\ne j$, the universe in
\labelcref{eq:membership-universe} has $m+1+\sum_{i=1}^r(|T_i|-1)$ elements.
The relations $C_i$ contain $rm$ pairs in total. 
By \labelcref{eq:table-rows}, the
relations $R_{i,j}$ contain $\mathcal{O}(r^3n^4)$ triples in total.

\subsection{Circuit evaluation by a quantifier-free formula}
\label{sec:eval-formula}

We express the evaluation of the circuit $\mathcal C_{k,r}$ from
\cref{lem:table-evaluation} by a quantifier-free formula.
Let $\overline{u}=(u_1,\ldots,u_k)$ be a tuple of first-order variables ranging over $I$ for the generator indices
and let $\overline{v}=(v_1,\ldots,v_r)$ be a tuple of
first-order variables ranging over $T_1 \times T_2 \times \cdots \times T_r$ 
for the values of the output gates $y_1,\ldots,y_r$ of the circuit $\mathcal{C}_{k,r}$.

Let $W$ be the set of wires of $\mathcal C_{k,r}$ and let $W_{\id} \subseteq W$ be the set of wires
leaving the constant gate of $\mathcal C_{k,r}$. To every wire $e \in W_{\id}$ we assign 
the variable $z_{\id}$ and to every wire $e \in W \setminus W_{\id}$ we assign a unique variable
$z_e$. To unify notation, we set $z_e = z_{\id}$ for every $e \in W_{\id}$. All variables $z_e$ range 
over $\bigcup_{i=1}^r T_i$. Let $\bar z$ list all variables $z_e$ ($e \in W$), where $z_{\id}$ is listed only once.

For $q\in[1,k]$ and $p\in[1,r]$, let $e_{q,p}\in W$ be the wire
leaving the input gate $x_{(q-1)r+p}$. For $i\in[1,r]$, let $o_i\in W$
be the wire entering the output gate $y_i$, and let $V_i$ be the set
of inner gates labelled with $\lambda_i$. For $c\in V_i$, let
$e_1(c), e_2(c)\in W$ be its two incoming wires ordered by $e_1(c) < e_2(c)$.
Write $f_i(c),\ldots,f_r(c)\in W$ for its outgoing wires ordered by $f_i(c) < f_{i+1}(c) < \cdots< f_r(c)$,
so that $f_j(c)$ carries the element $c_j \in T_j$ in \labelcref{eq:local-table}.
With this notation we define the quantifier-free formula
\begin{equation}
 \begin{aligned}
 \Eval_{k,r}(\overline{u},\bar z,\overline{v})  \ = \  {}&
 E(z_{\id}) \ \wedge \
 \bigwedge_{q=1}^k\bigwedge_{p=1}^r C_p(u_q,z_{e_{q,p}}) \ \wedge \\
 & \bigwedge_{i=1}^r\bigwedge_{c\in V_i}\bigwedge_{j=i}^r
 R_{i,j}(z_{e_1(c)},z_{e_2(c)},z_{f_j(c)}) \ \wedge \ \bigwedge_{i=1}^r v_i=z_{o_i}.
 \end{aligned}
 \label{eq:explicit-eval}
\end{equation}
Note that if, for example, the first incoming wire of a gate $c$ comes from the constant gate,
then $z_{e_1(c)}$ is $z_{\id}$. 

The formula $\Eval_{k,r}(\overline{u},\bar z,\overline{v})$ simulates the evaluation of the circuit $\mathcal{C}_{k,r}$ on arbitrary
input elements $g_{a_1}, \ldots, g_{a_k}$ with $\bar a=(a_1,\ldots,a_k)\in I^k$. To see this, consider a tuple 
$\bar a=(a_1,\ldots,a_k)\in I^k$ and set every variable $u_i$ to $a_i \in [1,m]$.
\begin{itemize}
\item The formula $E(z_{\id})$ forces the
value $\id$ for $z_{\id} = z_e$ for every variable $z_e$ with $e \in W_{\id}$. Hence, the wires leaving the constant gate
receive the correct value $\id$.
\item The formula $\bigwedge_{q=1}^k\bigwedge_{p=1}^r C_p(a_q,z_{e_{q,p}})$ forces the value $\tau(g_{a_q})[p]$ for the variable $z_{e_{q,p}}$.
For the circuit $\mathcal{C}_{k,r}$ this means that the input gates $x_1, \ldots, x_{kr}$ receive the coordinates
from $\tau(g_{a_1}),\ldots,\tau(g_{a_k})$ in this order.
\item The formula $ \bigwedge_{i=1}^r\bigwedge_{c\in V_i}\bigwedge_{j=i}^r
 R_{i,j}(z_{e_1(c)},z_{e_2(c)},z_{f_j(c)})$ enforces correct evaluation of the inner gates. To see this, consider an inner gate $c$ and assume that 
 during the evaluation of $\mathcal{C}_{k,r}$ the two incoming wires $e_1(c)$ and $e_2(c)$ carry the elements $t_1 \in T_i$ and $t_2 \in T_{\ge i}$, respectively.
 Assume that $\mathcal{A} \models \Eval_{k,r}(\overline{a},\bar z,\overline{v})$ enforces the values $t_1$ and $t_2$ for the variables $z_{e_1(c)}$ and $z_{e_2(c)}$,
 respectively. Then $\bigwedge_{j=i}^r R_{i,j}(z_{e_1(c)},z_{e_2(c)},z_{f_j(c)})$ enforces the values from $\lambda_i(t_1,t_2)$ for the variables $z_{f_i(c)}, z_{f_{i+1}(c)}, \ldots, z_{f_r(c)}$
 associated with the output wires $f_i(c), f_{i+1}(c), \ldots, f_r(c)$ of gate $c$.
 \item The formula $\bigwedge_{i=1}^r v_i=z_{o_i}$ forces the value of the $i$-th output wire for the variable $v_i$. 
\end{itemize}
The following lemma expresses the above intuition formally, where $\exists^{=1}$ stands for ``there exists a unique''.
For the third statement note that if some variable $u_q$ is set to a value outside $I$ for some $q\in[1,k]$,
then $C_1(u_q,z_{e_{q,1}})$ is false for every value assigned to $z_{e_{q,1}}$.

\begin{lemma}
\label[lemma]{lem:eval-correctness}
For every tuple $\bar a=(a_1,\ldots,a_k)\in I^k$ the following statements hold:
\begin{enumerate}[label=\textup{(\alph*)},ref=\thetheorem(\alph*)]
\item\label[lemma]{lem:eval-unique} $\mathcal{A} \models \exists^{=1} \bar z\bar v : \Eval_{k,r}(\bar a,\bar z,\overline{v})$,
\item\label[lemma]{lem:eval-output} $\mathcal{A} \models \forall \bar z \ \forall  \overline{v} : \Eval_{k,r}(\bar a,\bar z,\overline{v}) \to \overline{v}=\tau(g_{a_1}\cdots g_{a_k})$,
\item\label[lemma]{lem:eval-indices} $\mathcal{A} \models \forall \bar u \ \forall \bar z \ \forall  \overline{v} : \Eval_{k,r}(\bar u,\bar z,\overline{v}) \to \bar u \in I^{k}$.
\end{enumerate}
\end{lemma}

\subsection{Proof of \texorpdfstring{\cref{thm:membership}}{Theorem \getrefnumber{thm:membership}}}
\label{sec:membership-sentence}

Let $\bar t=(t_1,\ldots,t_r)$ be a tuple of new first-order variables for 
the coordinates of an element of $G$. To express that 
$G \neq S^k$, we use the $\Sigma_2$-sentence
\begin{equation}
 \Phi_{k,r} \ = \
 \exists \bar t  \;
 \forall \bar u \;
 \forall\bar z\;\forall \bar v  \left(
 \bigwedge_{i=1}^rP_i( t_i )
\ \wedge \ (\Eval_{k,r}(\overline{u},\bar z,\overline{v})
       \to \bar t \neq \bar v) \right),
 \label{eq:membership-sentence}
\end{equation}
where $\bar t \neq \bar v$ stands for $\bigvee_{i=1}^r t_i \neq v_i$.
Our reduction from $\coPD$ to $\pMC(\Sigma_2)$ maps the input instance $(S,k)$ to the model-checking
input $(\mathcal A, \Phi_{k,r})$.
The following lemma shows the correctness of this reduction.
\begin{lemma}
\label[lemma]{lem:membership-correctness}
For the structure $\mathcal A$ from \cref{sec:relational-tables},
\begin{equation}
 \mathcal A\models\Phi_{k,r}
 \quad\Longleftrightarrow\quad
 G\neq S^k.
 \label{eq:membership-correctness}
\end{equation}
\end{lemma}
\begin{proof}
Suppose $g\in G\setminus S^k$. Assign $\tau(g)$ to $\bar t$. Then
$ \bigwedge_{i=1}^r P_i(t_i)$ holds. Consider any assignment to $(\overline{u},\bar z,\overline{v})$
that satisfies $\Eval_{k,r}(\overline{u},\bar z,\overline{v})$. By 
\cref{lem:eval-indices}, the value of $\overline{u}$ is a tuple
$(a_1,\ldots,a_k)\in I^k$ and by \cref{lem:eval-output},
 the value of $\overline{v}$ is
$\tau(g_{a_1}g_{a_2}\cdots g_{a_k})$. Since $g_{a_1}g_{a_2}\cdots g_{a_k}\in S^k$,
this product is different from $g$. By uniqueness in \labelcref{eq:normal-form} we get $\bar t \neq \bar v$. Thus, the implication in
\labelcref{eq:membership-sentence} holds under every assignment to $(\overline{u},\bar z,\overline{v})$, which implies
$\mathcal A\models\Phi_{k,r}$.

Conversely, suppose $\mathcal A\models\Phi_{k,r}$ and fix a witness tuple $\bar b = (b_1, \ldots, b_r)$
for $\bar t$. Since the universe of $\mathcal A$ is nonempty, the conjuncts $P_i(t_i)$
imply that $b_i \in T_i$ for every $i\in[1,r]$.
By \labelcref{eq:normal-form}, the element $g=b_r\cdots b_1\in G$ satisfies
$\tau(g)=(b_1,\ldots,b_r)$. If $g\in S^k$, choose
$\bar a = (a_1,\ldots,a_k)\in I^k$ with $g=g_{a_1}\cdots g_{a_k}$ and assign
this tuple to $\overline{u}$. By \cref{lem:eval-unique} there is a unique
assignment to $\bar z\,\overline{v}$ satisfying $\Eval_{k,r}(\bar a,\bar z,\overline{v})$
and by \cref{lem:eval-output} this assignment sets $\overline{v}$ to $\tau(g) = (b_1,\ldots,b_r)$.
For this assignment the inequality $\bar t \neq \bar v$ is false, which contradicts $\mathcal A\models\Phi_{k,r}$.
Hence, we must have $g\notin S^k$ and thus $G \neq S^k$.
\end{proof}
It remains to argue that the reduction is fpt.
Let $N$ be the bit length of the diameter input. Since we assume that $k$ is encoded in binary, we have $N = \Theta(m d \log d + \log k)$.
All computations in \cref{sec:order-test,sec:short-chain} can be done in time $\poly(N)$.
The tables storing all values of the functions $\lambda_i$ from \cref{sec:local-tables} can also be computed in polynomial time.
By \cref{lem:table-evaluation} the circuit $\mathcal{C}_{k,r}$ has
$\mathcal{O}(k r!)$ gates. Since every gate has at most two incoming wires, the number of wires is also bounded by $\mathcal{O}(k r!)$.
Since $r \leq k+1$ by \cref{lem:short-chain}, the circuit $\mathcal{C}_{k,r}$ can be computed in fpt-time.
By \labelcref{eq:table-rows}
and \cref{sec:relational-tables}, the universe and all relations
of $\mathcal A$ have $\mathcal{O}(r^3n^4+rm+rn^2)$ elements and tuples in total. 
Therefore, the structure $\mathcal A$ can be computed in polynomial time too.
Finally, the size of the formula $\Phi_{k,r}$ is bounded in terms of $k$ and it is clearly computable from the circuit $\mathcal{C}_{k,r}$.
This concludes the proof of \cref{thm:membership} and hence of  \cref{thm:main}.

\section{Disclosure of AI use}

GPT-6 Astra produced a first version of the proof of \cref{thm:main}. 
The author rewrote the proof and thereby simplified some details. Apart from this, GPT-6 Astra was used
for literature search. The author takes full responsibility for the final content.


\begin{thebibliography}{10}

\bibitem{Babai2006}
L{\'a}szl{\'o} Babai.
\newblock On the diameter of {Eulerian} orientations of graphs.
\newblock In {\em Proceedings of the Seventeenth Annual {ACM-SIAM} Symposium on
  Discrete Algorithms ({SODA} 2006)}, pages 822--831. ACM Press, 2006.
\newblock \href {https://doi.org/10.1145/1109557.1109648}
  {\path{doi:10.1145/1109557.1109648}}.

\bibitem{BabaiS88}
L{\'{a}}szl{\'{o}} Babai and {\'{A}}kos Seress.
\newblock On the diameter of {Cayley} graphs of the symmetric group.
\newblock {\em Journal of Combinatorial Theory, Series {A}}, 49(1):175--179,
  1988.
\newblock \href {https://doi.org/10.1016/0097-3165(88)90033-7}
  {\path{doi:10.1016/0097-3165(88)90033-7}}.

\bibitem{CaiChenDowneyFellows1997}
Liming Cai, Jianer Chen, Rodney~G. Downey, and Michael~R. Fellows.
\newblock On the parameterized complexity of short computation and
  factorization.
\newblock {\em Archive for Mathematical Logic}, 36(4--5):321--337, 1997.
\newblock \href {https://doi.org/10.1007/s001530050069}
  {\path{doi:10.1007/s001530050069}}.

\bibitem{DemaineEtAl2011}
Erik~D. Demaine, Martin~L. Demaine, Sarah Eisenstat, Anna Lubiw, and Andrew
  Winslow.
\newblock Algorithms for solving {Rubik's} cubes.
\newblock In {\em Algorithms -- ESA 2011}, volume 6942 of {\em Lecture Notes in
  Computer Science}, pages 689--700. Springer, 2011.
\newblock \href {https://doi.org/10.1007/978-3-642-23719-5_58}
  {\path{doi:10.1007/978-3-642-23719-5_58}}.

\bibitem{EberhardMainiSabatiniTracey2026}
Sean Eberhard, Elena Maini, Luca Sabatini, and Gareth Tracey.
\newblock Diameter bounds for arbitrary finite groups and applications, 2026.
\newblock Preprint, arXiv:2604.15303.
\newblock \href {https://doi.org/10.48550/arXiv.2604.15303}
  {\path{doi:10.48550/arXiv.2604.15303}}.

\bibitem{EvenG81}
Shimon Even and Oded Goldreich.
\newblock The minimum-length generator sequence problem is {NP}-hard.
\newblock {\em Journal of Algorithms}, 2(3):311--313, 1981.
\newblock \href {https://doi.org/10.1016/0196-6774(81)90029-8}
  {\path{doi:10.1016/0196-6774(81)90029-8}}.

\bibitem{FlumGrohe2005}
J{\"o}rg Flum and Martin Grohe.
\newblock Model-checking problems as a basis for parameterized intractability.
\newblock {\em Logical Methods in Computer Science}, 1(1):1--36, 2005.
\newblock Article 2.
\newblock \href {https://doi.org/10.2168/LMCS-1(1:2)2005}
  {\path{doi:10.2168/LMCS-1(1:2)2005}}.

\bibitem{FlumG06}
J{\"o}rg Flum and Martin Grohe.
\newblock {\em Parameterized Complexity Theory}.
\newblock Texts in Theoretical Computer Science. An EATCS Series. Springer,
  Berlin, 2006.
\newblock \href {https://doi.org/10.1007/3-540-29953-X}
  {\path{doi:10.1007/3-540-29953-X}}.

\bibitem{FurstHopcroftLuks}
Merrick Furst, John~E. Hopcroft, and Eugene~M. Luks.
\newblock Polynomial-time algorithms for permutation groups.
\newblock In {\em Proceedings of the 21st Annual Symposium on Foundations of
  Computer Science, {FOCS} 1980}, pages 36--41. IEEE Computer Society, 1980.
\newblock \href {https://doi.org/10.1109/SFCS.1980.34}
  {\path{doi:10.1109/SFCS.1980.34}}.

\bibitem{HeSe14}
Harald~A. Helfgott and {\'{A}}kos Seress.
\newblock On the diameter of permutation groups.
\newblock {\em Annals of Mathematics}, 179(2):611--658, 2014.
\newblock \href {https://doi.org/10.4007/annals.2014.179.2.4}
  {\path{doi:10.4007/annals.2014.179.2.4}}.

\bibitem{Jerrum1985}
Mark Jerrum.
\newblock The complexity of finding minimum-length generator sequences.
\newblock {\em Theoretical Computer Science}, 36:265--289, 1985.
\newblock \href {https://doi.org/10.1016/0304-3975(85)90047-7}
  {\path{doi:10.1016/0304-3975(85)90047-7}}.

\bibitem{Lohrey2026}
Markus Lohrey.
\newblock Parameterized subset sum for integers and solvable permutation
  groups, 2026.
\newblock Preprint, arXiv:2611.27244.
\newblock \href {https://doi.org/10.48550/arXiv.2611.27244}
  {\path{doi:10.48550/arXiv.2611.27244}}.

\bibitem{LohreyRosowski2023}
Markus Lohrey and Andreas Rosowski.
\newblock On the complexity of diameter and related problems in permutation
  groups.
\newblock In {\em Proceedings of the 50th International Colloquium on Automata,
  Languages, and Programming, {ICALP} 2023}, volume 261 of {\em Leibniz
  International Proceedings in Informatics (LIPIcs)}, pages 134:1--134:18.
  Schloss Dagstuhl -- Leibniz-Zentrum f{\"u}r Informatik, 2023.
\newblock \href {https://doi.org/10.4230/LIPIcs.ICALP.2023.134}
  {\path{doi:10.4230/LIPIcs.ICALP.2023.134}}.

\bibitem{LohreyRosowski2025}
Markus Lohrey and Andreas Rosowski.
\newblock Parameterized complexity of factorization problems.
\newblock {\em Discrete Mathematics \& Theoretical Computer Science}, 27(3),
  2025.
\newblock Article 8.
\newblock \href {https://doi.org/10.46298/dmtcs.13087}
  {\path{doi:10.46298/dmtcs.13087}}.

\bibitem{LohreyThumm2026}
Markus Lohrey and Alexander Thumm.
\newblock Word length and diameter in permutation groups, 2026.
\newblock Preprint, arXiv:2609.26307.
\newblock \href {https://doi.org/10.48550/arXiv.2609.26307}
  {\path{doi:10.48550/arXiv.2609.26307}}.

\bibitem{McLoughlin1984}
Aileen~M. McLoughlin.
\newblock The complexity of computing the covering radius of a code.
\newblock {\em IEEE Transactions on Information Theory}, 30(6):800--804, 1984.
\newblock \href {https://doi.org/10.1109/TIT.1984.1056978}
  {\path{doi:10.1109/TIT.1984.1056978}}.

\bibitem{Roki13}
Tomas Rokicki, Herbert Kociemba, Morley Davidson, and John Dethridge.
\newblock The diameter of the {Rubik's Cube} group is twenty.
\newblock {\em {SIAM} Journal on Discrete Mathematics}, 27(2):1082--1105, 2013.
\newblock \href {https://doi.org/10.1137/120867366}
  {\path{doi:10.1137/120867366}}.

\bibitem{Seress}
{\'A}kos Seress.
\newblock {\em Permutation Group Algorithms}, volume 152 of {\em Cambridge
  Tracts in Mathematics}.
\newblock Cambridge University Press, Cambridge, 2003.
\newblock \href {https://doi.org/10.1017/CBO9780511546549}
  {\path{doi:10.1017/CBO9780511546549}}.

\end{thebibliography}

\end{document}